\documentclass[12pt]{amsart}
\usepackage{amsmath}
\usepackage[top=1.5in, bottom=1.5in, left=1.4in, right=1.4in]{geometry}  
\usepackage{geometry}
\usepackage{graphicx}
\usepackage{placeins}
\usepackage{amssymb}
\usepackage{epstopdf}
\usepackage{color}
\usepackage{hyperref}
\usepackage{url}
\usepackage{verbatim}
\usepackage[lined,algonl,boxed,norelsize]{algorithm2e}
\title[Quadratic Triangulations of Unimodular Zonotopes]{Quadratic Triangulations of \\
 Unimodular Zonotopes}
\author{Spencer Backman and  Francisco Santos}
\date{\today}

\numberwithin{equation}{section}
\theoremstyle{definition}

\newcounter{mainTheorem}
\newtheorem{theorem}{Theorem}[section]

\newtheorem{lemma}[theorem]{Lemma}
\newtheorem{definition}[theorem]{Definition}
\newtheorem{corollary}[theorem]{Corollary}

\newtheorem{remark}[theorem]{Remark}
\newtheorem{proposition}[theorem]{Proposition}
\newtheorem{example}[theorem]{Example}
\newtheorem{question}[theorem]{Questions}

\DeclareMathOperator{\aff}{aff}
\DeclareMathOperator{\lin}{lin}

\newcommand{\conv}{\operatorname{conv}}

\usepackage{todonotes}

\usepackage[protrusion=false]{microtype}
\begin{document}
\begin{abstract}
We prove that every unimodular zonotope admits a quadratic triangulation, i.e. a regular unimodular flag triangulation.  Thus its toric ideal has a quadratic Gr\"obner basis.  In the special case of graphical zonotopes, e.g. the standard permutahedron, this positively answers the Gr\"obner version of White's conjecture for the corresponding integral polymatroids, and strengthens results of Conca, Higashitani--Ohsugi, and Backman--Liu for this class.  We produce examples  demonstrating that the natural extension of our approach to hypergraphic polytopes, that is, general Minkowski sums of standard simplices, does not in general produce flag triangulations.

\end{abstract}

\maketitle
\makeatletter
\renewcommand{\@makefntext}[1]{%
  \raggedright\hangindent=1em\noindent\makebox[1em][l]{\@makefnmark}#1}
\makeatother

\section{Introduction}

Zonotopes are affine projections of cubes, and unimodular zonotopes are those zonotopes associated to unimodular projections.  Unimodular zonotopes give a geometric framework for studying regular matroids and have particularly well-behaved algebra, geometry, and combinatorics \cite{Stanley1981, BBY2019, Stanley1991, BrunsGubeladze1999, BJM2019, CrowleyPartida2026}.  

  In the present article we prove that \emph{all unimodular zonotopes admit quadratic triangulations}, i.e., regular unimodular flag triangulations. 

\begin{theorem}
\label{thm:main}
Let $Z\subset\mathbb{R}^n$ be a unimodular zonotope.  Let $Q$ be a regular cubical tiling of $Z$.  Let $w \in \mathbb{R}^n$ be generic.  Totally order the vertices of $Q$ according to their inner product with $w$, and refine $Q$ by a pulling triangulation using this order on its vertices.  The resulting triangulation $T$ is quadratic.
\end{theorem}

The toric ideal of an integral polytope is the defining ideal of the associated embedded toric variety.  Perhaps surprisingly, there has been no work directly investigating the combinatorics of the toric ideal of a general unimodular zonotope.  By a classical result of Sturmfels~\cite{Sturmfels1996}, our Theorem \ref{thm:main} implies that these toric ideals admit quadratic Gr\"obner bases with squarefree initial ideals. 
 For general unimodular zonotopes, we have not found quadratic generation being established in the literature.  We also note that it was recently shown in~\cite{Graham2026} that there exist integral parallelepipeds which do not admit unimodular triangulations, so our result cannot extend to general integral zonotopes.

In matroid theory, White's conjecture~\cite{White1980} posits that the toric ideal of every matroid base polytope is quadratically generated.  Herzog--Hibi~\cite{HerzogHibi2002} asked whether every such ideal admits a quadratic Gr\"obner basis.  Earlier this year, De~Loera--Ferroni--Morales--Rambau~\cite{DLFMR2026} and Backman--Cheung--Laso{\'n}--Liu--Micha{\l}ek~\cite{BCLLM2026} independently disproved this Gr\"obner version by demonstrating that the Fano matroid polytope does not admit a quadratic triangulation.%
\footnote{In the case of matroids, the existence of a quadratic triangulation is equivalent to the existence of a quadratic Gr\"obner basis~\cite{OhsugiHibi1999,Sturmfels1996}.}\textsuperscript{,}\footnote{Larson~\cite[Example~1.4]{Larson2026} also recently disproved the symmetric exchange version of White's conjecture.} While this strengthening of White's conjecture has been refuted, there are interesting classes of polymatroids which do admit quadratic triangulations, e.g. polypositroids~\cite{LamPostnikov2024}, where the standard alcove triangulation applies~\cite{LamPostnikov2007}.\footnote{The class of polypositroids includes hypersimplices, Schubert matroids, positroids, Pitman--Stanley polytopes and Loday's associahedron.
Recently, the second author and F. Criado have shown that a zonotope is a polypositroid if and only if it is the graphical zonotope of an outerplanar graph~\cite{CS2026}. Hence, all  polypositroidal zonotopes are unimodular, but not all unimodular zonotopes are polypositroidal.}
  The specialization of our result to the case of graphical zonotopes yields a positive solution to Herzog and Hibi's question for a different class of polymatroids.

There is an important class of polymatroids, equivalently integral generalized permutahedra, which generalize graphical zonotopes and are known by several different names: transversal polymatroids~\cite{HerzogHibi2002}, integral $y$-generalized permutahedra~\cite{Postnikov2009}, or hypergraphic polytopes; these are the Minkowski sums of standard simplices.
It was proven by Conca~\cite[Theorem~3.5]{Conca2007} via commutative algebraic methods that the toric rings of such polytopes are Koszul, which implies that their toric ideals are quadratically generated.  It was demonstrated by Laso{\'n}--Micha{\l}ek that the toric ideals satisfy the symmetric exchange version of White's conjecture, which also proves they are quadratically generated \cite{LasonMichalek2014}.  This symmetric exchange result was rediscovered by Nicklasson \cite{Nicklasson2022}.\footnote{The symmetric version of White's conjecture for hypergraphic polytopes was also rediscovered by the first author in 2016 via an interpretation of the lattice points in such polytopes as indegree sequences of hypergraph orientations.}  Quadratic generation was rediscovered by Higashitani--Ohsugi~\cite{HigashitaniOhsugi2020}, who also proved that the associated toric ideal has a square-free initial ideal.   In a related direction, Backman--Liu~\cite{BackmanLiu2025} proved that every integral generalized permutahedron admits a regular unimodular triangulation, which \emph{a posteriori} implies the existence of a square-free (but perhaps not quadratic) initial ideal for Minkowski sums of standard simplices.

\begin{figure}[!t]
\centering
\setlength{\captionindent}{0pt}
\setlength{\abovecaptionskip}{6pt}
\includegraphics[width=0.35\linewidth,trim=0 28 0 28,clip]{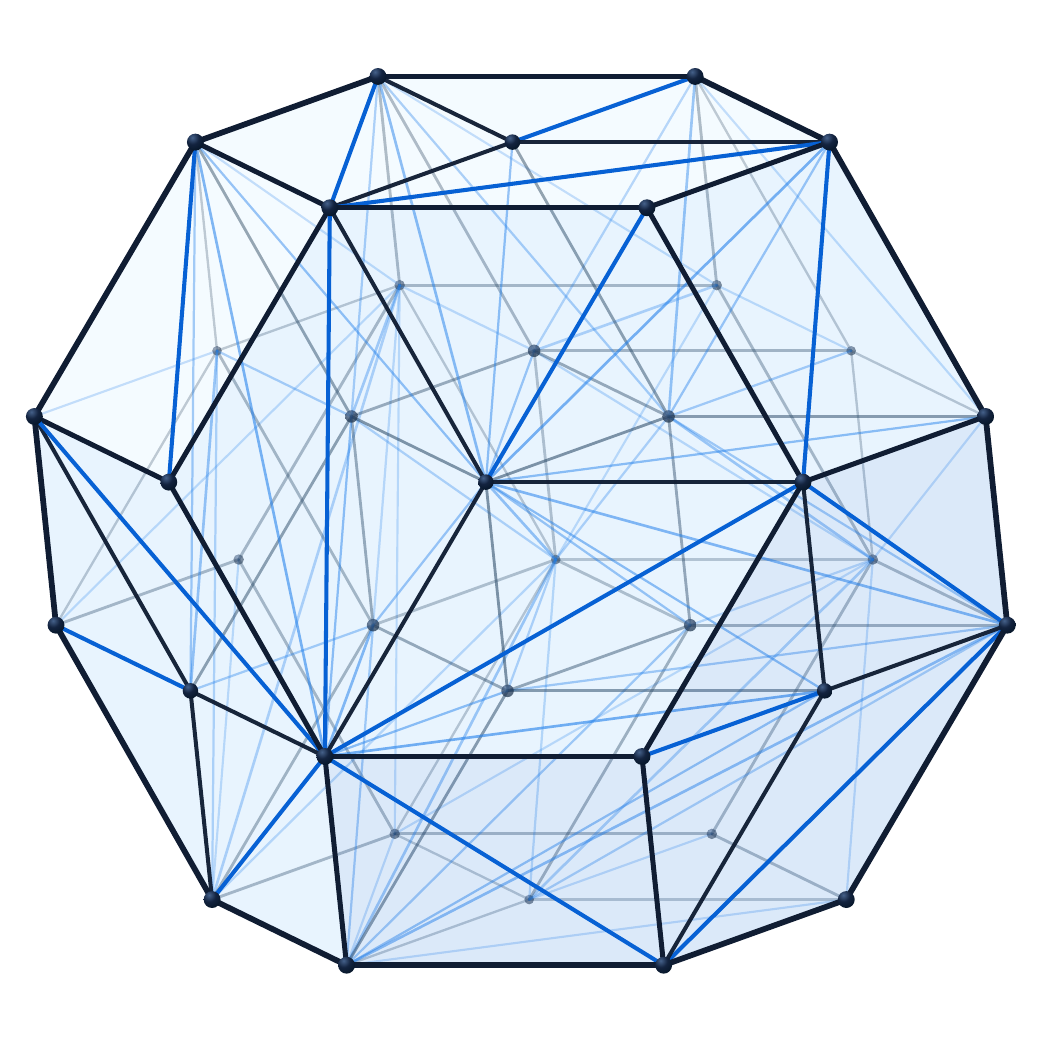}
\caption{An example of our quadratic triangulation of the permutahedron.}
\label{fig:permutahedron}
\end{figure}

In the case of graphical zonotopes, our result strengthens the above works of Conca, Higashitani--Ohsugi, and Backman--Liu.  To the best of our knowledge, this is the first demonstration that the standard permutahedron admits a quadratic triangulation.  Recently, there has been a wave of interest in subdivisions of the standard permutahedron \cite{HHMP2019,NT2023,NST2024,KSS2026} and triangulations of these subdivisions \cite{DSW2025,BDW2026}, which are motivated by the geometry of flag varieties and Artin groups.  This story is thematically parallel to ours, as those triangulations are sometimes staircase triangulations of subdivisions into combinatorial cubes.  However, those triangulations use only the vertices of the permutahedron whereas we use all of its lattice points.

We investigate extending Theorem~\ref{thm:main} to all hypergraphic polytopes where the natural generalizations of regular cubical tilings are regular fine mixed subdivisions.  It is easy to show that any pulling triangulation of such a regular fine mixed subdivision is a regular unimodular triangulation~(Theorem~\ref{thm:pulling-in-hypergraph}). 
However, they are not automatically flag even if the pulling is done with respect to a linear ordering of the vertices (we call this a \emph{linear pulling}, see Definition~\ref{def:linear-pulling}). In fact, we produce a hypergraphic polytope $P$ such that for each fine mixed subdivision $\mathcal{S}$ of $P$, there exists a direction $w$ such that the linear pulling triangulation of $\mathcal{S}$ in the direction $w$ is not flag~(Example~\ref{exm:minimal}). Our example has dimension $3$ with only three summands, and is minimal with respect to both parameters (Proposition~\ref{prop:nonface-bound}).

These results motivate the following questions, in decreasing strength:
\begin{question}\leavevmode
\enlargethispage*{\baselineskip}
\begin{enumerate}
\item Does every regular fine mixed subdivision of a hypergraphic polytope admit a linear pulling triangulation which is flag?
\item Does every  hypergraphic polytope admit a regular fine mixed subdivision which yields a linear pulling triangulation which is flag?
\item Does every hypergraphic polytope admit a quadratic triangulation?
\end{enumerate}
\end{question}

\section{Preliminaries}
We here recall all of the relevant definitions for understanding our results.  We refer the reader to De~Loera--Rambau--Santos~\cite{DLRS2010} and Haase--Paffenholz--Piechnik--Santos~\cite{HPPS2021} for further background on triangulations, and to Huber–Rambau–Santos~\cite{HRS2000} and Santos~\cite{Santos2005} for background on mixed subdivisions and zonotopal tilings.
\begin{definition}
 Given sets $X_1, 
\ldots, X_k \subseteq \mathbb{R}^n$, their \emph{Minkowski sum} is $$\sum_{i=1}^k X_i = \left\{ \sum_{i=1}^k v_i: v_i \in X_i\right\}.$$
\end{definition}

\begin{definition}
Let $u,v \in \mathbb{R}^n$ be points.  We let $[u,v]$ denote the line segment connecting $u$ and $v$.  Given a collection of line segments $X = \{[u_i, v_i]:1 \leq i \leq k\}$, the associated \emph{zonotope} $Z_X$ is the Minkowski sum of the line segments in $X$.  A zonotope $Z_X$ is \emph{unimodular} if the segments in $X$ are integral, and the matrix $M_X$ having columns $\{u_i-v_i:1\leq i \leq k\}$ is unimodular.
\end{definition}

\begin{definition}

    A \emph{subdivision} of a polytope $P$ is a finite collection $\mathcal{S}$ of polytopes such that
    
    \begin{enumerate}
        \item $\bigcup_{Q \in \mathcal{S}} Q =P$,
        \item for each $Q \in \mathcal{S}$ and $F$ a face of $Q$, we have $F \in \mathcal{S}$, and
        \item for any $Q$, $R \in \mathcal{S}$, the intersection $Q \cap R$ is a face of both $Q$ and $R$.
        
    \end{enumerate}

A polytope in $\mathcal{S}$ is a \emph{cell} of $\mathcal{S}$.
\end{definition}

\begin{definition}
Let $P_1, \ldots , P_k \subset \mathbb{R}^n$ be polytopes and let $P = P_1 + \ldots + P_k$.  A \emph{mixed subdivision} of $P$ is a subdivision such that each cell $C$ is given a label $(C_1, \ldots , C_k)$ such that 
\begin{enumerate}
\item each $C_i$ is the convex hull of a subset of the vertices of $P_i$,
    \item $C = C_1 + \ldots + C_k$, and
    \item if $C, C'$ are cells such that $C \subseteq C'$, then $C_i \subseteq C_i'$.
\end{enumerate}
A mixed subdivision is \emph{fine} when each $C_i$ is a simplex and $\dim(C_1) + \ldots + \dim(C_k) = \dim(C)$ for every $C$.
\end{definition}

\begin{definition}
A \emph{zonotopal tiling} of the zonotope $Z_X$ is a mixed subdivision of $Z_X$.  A \emph{cubical zonotopal tiling} of the zonotope $Z_X$ is a fine mixed subdivision of $Z_X$.  \end{definition}

\begin{lemma}\label{lem:unimzonlattice}(see \cite[Corollary~4.1.5]{BBY2019}
\cite[proof of Proposition~16]{DallPfeifle2014})
Let $\mathcal{S}$ be a cubical zonotopal tiling of a unimodular zonotope $Z_X$.  The lattice points of $Z_X$ are exactly the vertices of $\mathcal{S}$, and each cubical cell in $\mathcal{S}$ is unimodularly equivalent to a standard cube.
\end{lemma}

\begin{definition}
    A \emph{triangulation} of a polytope $P$ is a subdivision $\mathcal{T} = \{T_1,\allowbreak \ldots, T_k\}$ of $P$ such that each polytope $T_i$ is a simplex.
\end{definition}

\begin{definition}
    Let $P \subset \mathbb R^n$ be a polytope and $S$ a finite subset of $P$ containing the vertices of $P$. Given a function $f : S \to \mathbb R$, the subdivision \emph{induced} by $f$ is the subdivision of $P$ formed by projecting the lower faces of the polytope
    \[
    \conv\{ (x,f(x)) : x \in S \} \subset \mathbb R^{n+1}.
    \]    
    A subdivision is \emph{regular} if it is induced by some function $f$.
\end{definition}

Given a set $S \subseteq \mathbb R^n$, let $\lin(S)$ denote the linear subspace of $\mathbb R^n$ with the same dimension and parallel to $\aff(S)$.

\begin{definition}
    A lattice simplex $T$ is \emph{unimodular} if it has normalized volume 1.  Equivalently, if $T$ has vertices $v_0,\ldots, v_d \in \mathbb{Z}^n$, then $T$ is unimodular whenever a maximal linearly independent set of edge vectors $\{v_i-v_j\}$ forms a lattice basis for  $\lin(T) \cap \mathbb{Z}^n$.  A triangulation $\mathcal{T}$ is unimodular if each simplex in $\mathcal{T}$ is unimodular.
\end{definition}

\begin{definition}
    Let $\mathcal{T}$ be a triangulation of a polytope $P$.  We say that $\mathcal{T}$ is \emph{flag} if for any set of vertices $u_1, \ldots, u_k \in \mathcal{T}$ such that $[u_i,u_j] \in \mathcal{T}$ for all $1 \leq i,j \leq k$, we have that $u_1, \ldots, u_k$ form the vertices of a simplex in $\mathcal{T}$.
\end{definition}

\begin{definition}
    A \emph{quadratic triangulation} of a polytope $P$ is a regular unimodular flag triangulation of $P$.
\end{definition}

\begin{theorem}[Sturmfels~{\cite[Thm.~8.3, Cor.~8.4 and 8.9]{Sturmfels1996}}]
Let $P \subset \mathbb{R}^n$ be an integral polytope such that $P \cap \mathbb{Z}^n$ affinely spans $\operatorname{aff}(P) \cap \mathbb{Z}^n$ as a lattice, and let $I$ be the toric ideal of $P \cap \mathbb{Z}^n$. Let $w:P\cap \mathbb{Z}^n \to \mathbb{R}$ be a function and $in_w(I)$ be the initial ideal of $I$ obtained using $w$ as weights for the variables. Assume $w$ is generic enough so that $in_w(I)$ is a monomial ideal. Then,
\begin{enumerate}
    \item The subdivision $\mathcal T$ induced by $w$ is a  triangulation. 
    \item $\mathcal T$ is unimodular if and only if $in_w(I)$ is square-free.
    \item $\mathcal T$ is flag and unimodular (i.e., quadratic) if and only if $in_w(I)$
    is quadratic and square-free. In this case, the corresponding reduced Gr\"obner basis of $I$ is also quadratic.
\end{enumerate}
\end{theorem}

\begin{definition}
    Let $\Delta_{a_1-1}, \ldots, \Delta_{a_k-1}$ be simplices and identify their vertices with $[a_1], \ldots, [a_k]$.  The staircase triangulation of the product $\Delta_{a_1-1} \times \ldots \times \Delta_{a_k-1}$ is a triangulation whose cells correspond to the simplices in the order complex of the poset $[a_1] \times \ldots \times [a_k]$.
\end{definition}

   We note that the staircase triangulation of $\Delta_{a_1-1} \times \ldots \times \Delta_{a_k-1}$ is flag because it is an order complex.

\begin{definition}
\label{def:linear-pulling}
    Let $C$ be a polytopal subdivision, and let $v$ be a vertex of $C$.  The \emph{pulling refinement of $C$ at $v$} is the refinement of $C$ obtained by replacing the cells containing $v$ with the collection of cells $\conv(F \cup \{v\})$ where $F$ is a face of $C$ which does not contain $v$, but is a face of a cell containing $v$, i.e. $F$ is in the link of $v$.  A \emph{pulling triangulation} of $C$ is a triangulation obtained by pulling the vertices of $C$ in some particular order.  
    
    Take $w$ to be a linear functional on $\mathbb{R}^n$ such that for each pair of vertices $u,v \in C$, we have $w(u) \neq w(v)$  and totally order the vertices of $C$ as $v_1, \ldots , v_k$ so that $w(v_1) < \ldots <w(v_k)$.  We refer to the triangulation of $C$ obtained by pulling its vertices in the order $v_1, \ldots, v_k$ as a \emph{linear pulling triangulation} of $C$.
\end{definition}

We note that if $C$ is regular then so is the pulling of $C$ at $v$; we take the height function $f$ which induces $C$ and reduce the height value at $v$ by $\epsilon >0$ which is sufficiently small~\cite[Lemma~4.3.12]{DLRS2010}.  We will use the following classical fact realizing staircase triangulations as pulling triangulations~\cite[Proposition~6.2.15 and Remark~6.2.17]{DLRS2010}.

\begin{lemma}\label{lem:pullequalsstair}
    Let $\Delta_{{a_1}-1}, \ldots, \Delta_{a_k-1}$ be simplices, and let $w$ be a generic linear functional.  Order the vertices of each $\Delta_{a_i-1}$ according to their inner product with $w$.  Then the linear pulling triangulation of  $\Delta_{a_1-1} \times \ldots \times \Delta_{a_k-1}$ according to $w$ is equal to the staircase triangulation of $\Delta_{a_1-1} \times \ldots \times \Delta_{a_k-1}$.
\end{lemma}

\begin{proof}
This follows by induction: after pulling the smallest vertex in the product, the new maximal cells are pyramids over facets, and the facets are themselves products of simplices.  By induction, the pulling triangulations of these facets give the staircase triangulations there.  By adjoining the smallest vertex, we obtain the staircase triangulation of the original product.
\end{proof}

\section{Quadratic triangulations of unimodular zonotopes}

\begin{figure}
\centering
\setlength{\abovecaptionskip}{6pt}
\includegraphics[width=0.6\textwidth]{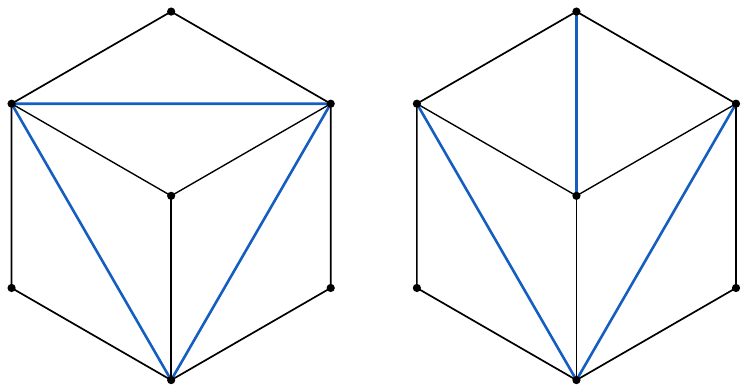}
\caption{Regular unimodular triangulations refining a cubical tiling of the hexagonal zonotope. Left: a non-flag triangulation. Right: our flag triangulation via pulling along the vertical direction.}
\label{fig:hexagon}
\end{figure}

The following is the main result of this article.

\begin{theorem}\label{thm:mainflag}
Let $X$ be a collection of line segments, let $Z_X$ be the zonotope associated to $X$, and  let $C$ be a cubical tiling of $Z_X$.  Take $w$ a generic linear functional and let $T$ be the associated linear pulling triangulation of $C$.  Then $T$ is flag.
\end{theorem}

\begin{proof}
Without loss of generality, we translate the segments in $X$ so that each is of the form $[0,u_i]$ with $w(u_i)>0$.  Now, by the definition of a mixed subdivision, we can naturally identify each vertex of $C$ with the collection of nonzero segment endpoints which appear in the corresponding sum, and this is naturally identified with a subset of $X$. For each vertex $v$ of $C$, let $S_v$ denote this subset of generators so that $v=\sum_{u_i\in S_v} u_i$.  For any cubical cell $B$ in $C$, we can express $B = v  + \sum_{i \in A} [0,u_i]$ for a well-chosen $v$, and thus we can identify the cubical cell with the Boolean interval $[S_v, S_{v'}]$ where $v' = v+\sum_{i \in A} u_i.$

We claim that two vertices $v$ and $v'$ of $C$ form an edge in the triangulation $T$ if and only if they belong to a common cubical cell, and $S_v$ and $S_{v'}$ are comparable. To see this, note that Lemma \ref{lem:pullequalsstair} says that our pulling triangulation restricted to each cell $B$ is a staircase triangulation of this parallelepiped and the condition  that $S_v$ and $S_{v'}$ are comparable sets is exactly the pairwise order complex condition for the Boolean lattice. 

Let $v_1,\dots, v_k$ form the vertices of a clique in the graph of $T$. Then all of the corresponding sets $S_{v_i}$ are pairwise comparable, which implies we can assume without loss of generality that $S_{v_1}\subset \dots \subset S_{v_k}$.

Now, since $v_1$ and $v_k$ form an edge, there is a cubical cell $B$ containing $S_{v_1}$ and $S_{v_k}$.  This implies that $B$ contains the set of all vertices associated with intermediate sets, including the $S_{v_i}$. This forces the clique in question to be contained in the triangulation of $B$.  Since $B$ is triangulated by a staircase triangulation which is flag, $\{v_1,\dots,v_k\}$ is a cell in $T$.
\end{proof}

\begin{corollary}
Every unimodular zonotope $Z_X$ admits a quadratic triangulation.
\end{corollary}

\begin{proof}
Consider any regular cubical tiling of $Z_X$ and triangulate it as in Theorem \ref{thm:mainflag}. By construction, the triangulation is a pulling refinement of a regular subdivision, hence it is regular.  Each cubical cell is unimodularly equivalent to a cube and the triangulation restricts to a staircase triangulation of this cube, which is unimodular.  Thus the triangulation $T$ is unimodular.  Finally, Theorem \ref{thm:mainflag} gives that the triangulation is flag.
\end{proof}

We note that in recent work, Jiang--Zhou independently observe that for graphical zonotopes, the above triangulation is unimodular, and assert that it is regular, although they do not discuss flagness \cite{JiangZhou2026}.

\begin{remark}\label{rmk:zonotopalpullingdata}
It follows from the proof of Theorem \ref{thm:mainflag} that the linear pulling triangulation depends only on which vertex of $Z_X$ is minimized by $w$.  Here is another way to see this:  for each individual cubical cell $B$, it is clear that the linear pulling triangulation of $B$ only depends on the vertex which $w$ minimizes.  Hence the triangulation of $Z_X$ depends on which chamber of the common refinement of the normal fans of the cells in $C$ contains $w$, and this common refinement is precisely the normal fan of $Z_X$.
\end{remark}

\begin{figure}[!ht]
\centering
\setlength{\captionindent}{0pt}
\setlength{\abovecaptionskip}{6pt}
\includegraphics[width=0.65\linewidth]{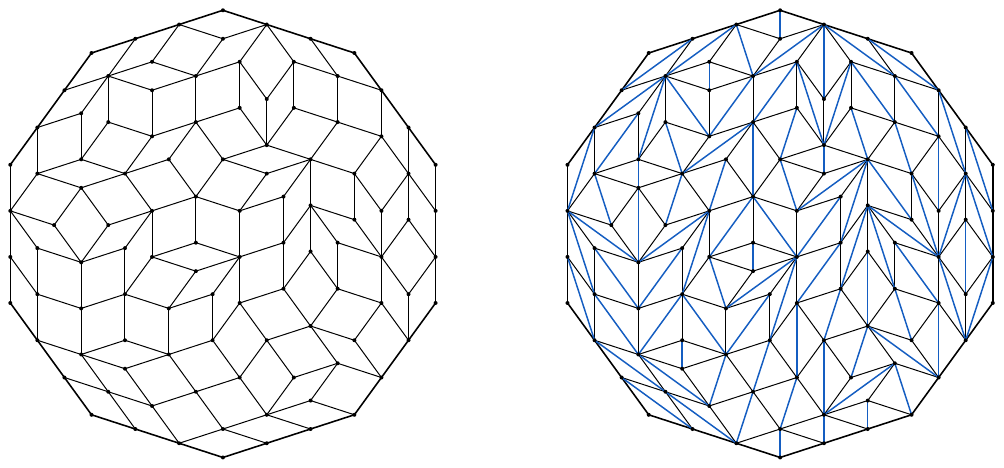}
\caption{A cubical tiling of a decagon and our triangulation of this tiling.}
\label{fig:decagon}
\end{figure}

\FloatBarrier
\section{Hypergraphic polytopes}
\label{sec:hypergraphic}

In this section we consider linear pulling triangulations of fine mixed subdivisions of hypergraphic polytopes.  

\begin{definition}
    Let $A \subseteq [n]$, and denote the standard simplex by $\Delta_A = \conv\{e_i: i \in A\}$.  Let $A_1, \ldots, A_m \subseteq [n]$ and set ${\mathcal H} = \{A_1, \ldots, A_m\}$.  Then we refer to the polytope $P_{\mathcal H}=\sum_{i=1}^{m}\Delta_{A_i}$ as a \emph{hypergraphic polytope}.
\end{definition}

These form a well-behaved family of integral generalized permutahedra which includes the graphical zonotopes, which are obtained when $|A_i|=2$ for every $i$~\cite{Postnikov2009}.  
For considerations of the geometry of $P_{\mathcal H}$ it is convenient to consider the following bipartite graph on the vertex set $([n], \mathcal{H})$:
   \[ 
   G_{\mathcal{H}}:=
   \{ \{i,j\}: e_i \in \Delta_{A_j}\}=
   \{ \{i,j\}: i \in {A_j}\}.
   \]

To the hypergraph $\mathcal{H}$ (equivalently, to its associated bipartite graph $G_\mathcal{H}$) one can associate not only the hypergraph polytope $P_\mathcal{H}\subset \mathbb{R}^n$ but also the \emph{(bipartite) root polytope} $Q_\mathcal{H}\subset \mathbb{R}^{n+m}$ with vertex set
\[
\{ (e_i,e_j): i \in {A_j}\}\subset \Delta_{[n]}\times \Delta_{[m]}.
\]
The Cayley Trick~\cite{HRS2000,Santos2005} bijects triangulations of $Q_\mathcal{H}$ to fine mixed subdivisions of $P_\mathcal{H}$.
 Assuming connectedness of $\mathcal{H}$, both families of objects are nicely encoded in the language of spanning trees and cycles of $G_{\mathcal{H}}$~\cite[Section 14]{Postnikov2009}.

 Regarding cycles, since $G_{\mathcal{H}}$ is bipartite every cycle in it has even length and  decomposes naturally into its odd and even halves.\footnote{While there is some ambiguity as to which is the odd half of the cycle and which is the even half, the partition is well-defined.} We call these the two \emph{sides} of the cycle.%
 \footnote{There are several different related perspectives on fine mixed subdivisions of hypergraphic polytopes which are collected in Yao \cite{Yao2025}.}

\begin{lemma}\label{lem:finespanningtree}
Let $G_\mathcal{H}$ be the bipartite graph corresponding to $P_{\mathcal{H}}$.  Then,
every maximal cell in every fine mixed subdivision of $P_{\mathcal{H}}$ corresponds to some spanning tree of $G_\mathcal{H}$.    Moreover, a collection $\mathcal{S}$ of spanning trees gives a fine mixed subdivision precisely when no pair of spanning trees in $\mathcal{S}$ contains respectively the even and odd sides of a cycle of $G_{\mathcal{H}}$, and the set $ \mathcal{S}$ is of maximum cardinality given this condition.
\end{lemma}

In the following lemma we call \emph{non-face} of $\mathcal{S}$ a subgraph of $G_{\mathcal{H}}$ not contained in any spanning tree of it.

\begin{lemma}\label{cor:minnonface}
Let $\mathcal{S}$ be a fine mixed subdivision of $P_{\mathcal{H}}$.
\label{coro:finespanningtree}
\begin{enumerate}
    \item At least one of the odd and even sides of each cycle
    of $G_{\mathcal{H}}$ is a non-face.
    \item Let $F$ be a minimal non-face of $\mathcal{S}$. Then, there is a cycle $C$ in $G_{\mathcal{H}}$ such that $F$ equals one side of $C$ and the other side of $C$ is contained in a mixed cell of $\mathcal{S}$.
\end{enumerate}
\end{lemma}

\begin{proof}
    Part (1) is a rephrasing of the necessary condition for $\mathcal{S}$ stated in Lemma~\ref{lem:finespanningtree}.

    For part (2), let $F$ be a minimal non-face.   We know that $F$ must be a forest, otherwise $F$ contains a cycle $C$ and by minimality the two sides of this cycle would each form a face, but this would contradict Lemma~\ref{lem:finespanningtree} for any pair of spanning trees containing the two sides of the cycle.  Now, by \cite[Proposition~4.2 and Lemma~6.1]{GNP2024} there exists a spanning tree $B \in \mathcal{S}$ such that $B\cup F$ contains a cycle $C$ with one side of the cycle $C^+ \subseteq F$ and $C^- \subseteq B$.  Because $C^-$ is a face, we know by part (1) that $C^+$ is a non-face.   By minimality of $F$ we must have that $C^+ = F$.
\end{proof}

Each cell $B$ in a fine mixed subdivision of a hypergraphic polytope is a direct sum $B=B_1 + \dots+B_m$ of faces $B_i\subseteq \Delta_{A_i} \subseteq \Delta_{[n]}$ of the standard simplex. 
Hence, Lemma~\ref{lem:pullequalsstair}  implies that we can use the same method to refine fine mixed subdivisions that we used for graphical zonotopes.  But now we cannot guarantee flagness, only regularity and unimodularity.\footnote{These linear pulling triangulations are easily seen to be different from the regular unimodular triangulations considered by Backman--Liu~\cite{BackmanLiu2025}.}

\begin{theorem}
\label{thm:pulling-in-hypergraph}
    Let $P_\mathcal{H}\subset \mathbb{R}^n$ be a hypergraphic polytope and $\mathcal{S}$ be a regular fine mixed subdivision of it. 
    Take $w$ a generic linear functional and order the vertices of $\mathcal{S}$ as $v_1, \ldots, v_N$ according to evaluation of $w$ so that $w(v_1) < \cdots < w(v_N)$.  Let $T$ be the linear pulling triangulation of $\mathcal{S}$ with respect to $w$.  Then  $T$ is regular and unimodular, but not necessarily flag.
\end{theorem}

\begin{proof}
Every pulling refinement of a regular subdivision is regular~(\cite[Lemma~4.3.12]{DLRS2010}).  Unimodularity follows as every pulling triangulation of a product of standard simplices is unimodular (see \cite[Theorem~2.3]{HPPS2021}).  That the triangulation may not be flag is established in Example~\ref{exm:minimal}.
\end{proof}

For understanding Example~\ref{exm:minimal}, let us state some general properties of hypergraphic polytopes and of their regular unimodular linear pulling triangulations.

\begin{lemma}\label{lem:vertices}\cite[proof of Proposition~14.12]{Postnikov2009} \cite[Lemma~4.3(3) and its proof]{GNP2024}
Let $\mathcal{H}$ be a hypergraph on the ground set $[n]$.  Let $\mathcal{S}$ be a fine mixed subdivision of $P_{\mathcal{H}}$, which we identify with a collection of spanning trees of $G_{\mathcal{H}}$ as in Lemma \ref{lem:finespanningtree}.  Then the lattice points of $P_{\mathcal{H}}$ are exactly the vertices of $\mathcal{S}$ and, as a cell of $\mathcal{S}$, each vertex is labeled as $(a_i)_{i=1}^m$ with $a_i \in A_i$ for each $i$ and
with $\{(a_i,A_i): 1\leq i \leq m\}$ contained in some spanning tree in $\mathcal{S}$.  
\end{lemma}

A difference between the hypergraphic and the zonotopal cases is that in the hypergraphic case the pulling triangulation of a fine mixed subdivision produced by a functional $w$ depends on more information than which vertex of $P_{\mathcal{H}}$ is minimized by $w$.  For example, take the triangular prism $\Delta_{\{1,2,3\}} + \Delta_{\{1,4\}}$, which is already a fine mixed subdivision of itself.  
Assuming, e.g., that the minimum of $w$ is $(1,1)$, we still need to know which of $(2,4)$ and $(3,4)$ is smaller for $w$ in order to triangulate the quadrilateral face $\Delta_{\{2,3\}} + \Delta_{\{1,4\}}$.  However the following lemma shows that a pulling refinement here is determined by the relative order of the entries of $w$.

\begin{lemma}\label{lem:relorder}
 Let $P_\mathcal{H}\subset \mathbb{R}^n$ be a hypergraphic polytope and $\mathcal{S}$ be a regular fine mixed subdivision of $P_\mathcal{H}\subset \mathbb{R}^n$.  Let $T$ be a linear pulling triangulation of $\mathcal{S}$ via a linear functional $w$.  Then $T$ is determined by the relative order of the entries in $w$.
\end{lemma}
\begin{proof}
As observed in Remark \ref{rmk:zonotopalpullingdata}, a linear pulling triangulation of $\mathcal{S}$ via $w$ is determined by which chamber of the common refinement of all normal fans of cells of a fine mixed subdivision contains $w$.  All cells of a fine mixed subdivision of a hypergraphic polytope are generalized permutahedra, thus the common refinement of their normal fans is a coarsening of the braid arrangement.  Hence any linear functionals coming from a common chamber of the braid arrangement will define the same pulling triangulation. The statement of the lemma follows from the standard identification of such chambers with total orders on the ground set $[n]$.
\end{proof}

Moreover, we still have the following property that we used (for zonotopes) in the proof of Theorem~\ref{thm:mainflag}.

\begin{lemma}
 Let $T$ be as in Lemma \ref{lem:relorder}.  A subset $\{v_1,\dots,v_t\}$ of vertices of $\mathcal{S}$ is a face in $T$ if and only if:
    \begin{enumerate}
        \item They belong to a common cell $B \in \mathcal{S}$.
        \item There exists a reordering of the $v_i$ such that the corresponding $m$-tuples from Lemma \ref{lem:vertices} form a chain in the coordinate-wise order with respect to $w$.
    \end{enumerate}
\end{lemma}

We are now ready to present our examples of linear pulling triangulations which fail to be flag, for regular fine mixed subdivisions of hypergraphic polytopes.

\begin{example}
    \label{exm:minimal}
    Consider the hypergraphic polytope
\[
P_{\mathcal{H}} = \Delta_{A_1} + \Delta_{A_2} + \Delta_{A_3} \subseteq \mathbb{R}^4, 
\quad
A_1=\{1,2,4\}, \ A_2=\{1,3\}, \ A_3=\{2,3\}.
\]
$P_{\mathcal{H}}$ is three-dimensional; it is the sum of a triangular face and two edges of the tetrahedron with labels $[1,2,3,4]$.
The bipartite graph $G_{\mathcal{H}}$ has a single cycle of length 6 and thus has 6 spanning trees.  $P_{\mathcal{H}}$ has two fine mixed subdivisions $\mathcal{S}_-$ and $\mathcal{S}_+$, each with 3 maximal cells which group the spanning trees of $G_{\mathcal{H}}$ corresponding to the parity of which edge is missing.  Both of these subdivisions are regular -- this can be seen by direct inspection or by, for example, appealing to \cite[Proposition~2.13 and Section~5.1]{Santos2002}.
\begin{figure}[!ht]
\centering
\includegraphics[width=.92\textwidth]{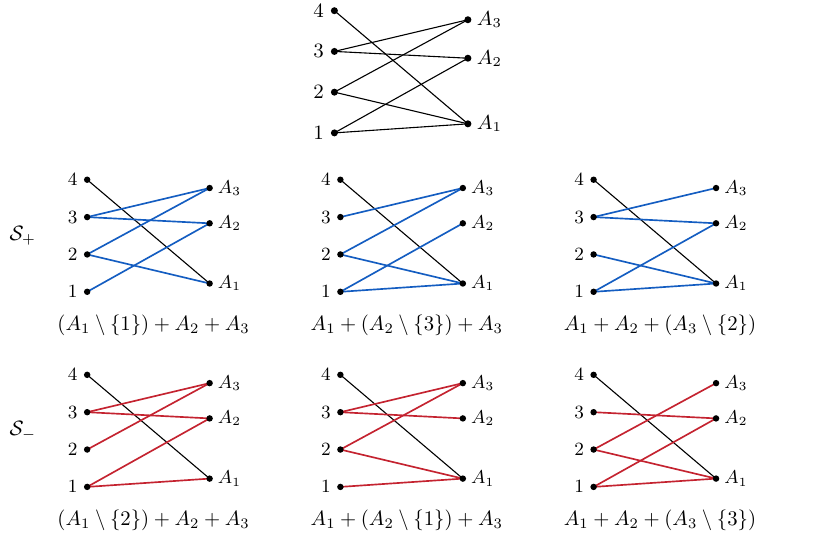}\par
\vspace{24pt}
\includegraphics[width=.8\textwidth]{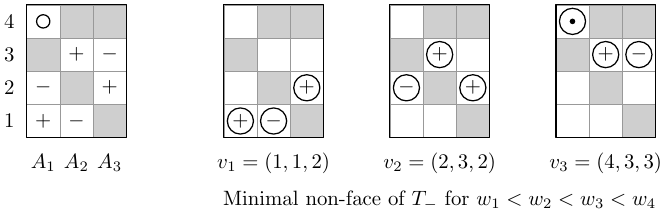}
\setlength{\abovecaptionskip}{8pt}
\caption{Example~\ref{exm:minimal}.}
\label{fig:minimal}
\end{figure}
\end{example}

\begin{proposition}
    \label{prop:minimal}
    Let $w=(w_1,w_2,w_3,w_4)$   have distinct entries. Let $T_-$ and $T_+$ denote the pulling refinements of $\mathcal{S}_-$ and $\mathcal{S}_+$ with respect to $w$. Then:
    \begin{enumerate}
        \item $T_+$ is not flag if, and only if, $w_1$ is neither the minimum nor the maximum of $\{w_1,w_2,w_4\}$ and $w_3$ is either the minimum or the maximum of $\{w_1,w_2,w_3\}$.
        \item $T_-$ is not flag if, and only if, $w_2$ is neither the minimum nor the maximum of $\{w_1,w_2,w_4\}$ and $w_3$ is either the minimum or the maximum of $\{w_1,w_2,w_3\}$.
    \end{enumerate}
\end{proposition}

\begin{figure}[!ht]
\centering
\includegraphics[width=.82\textwidth]{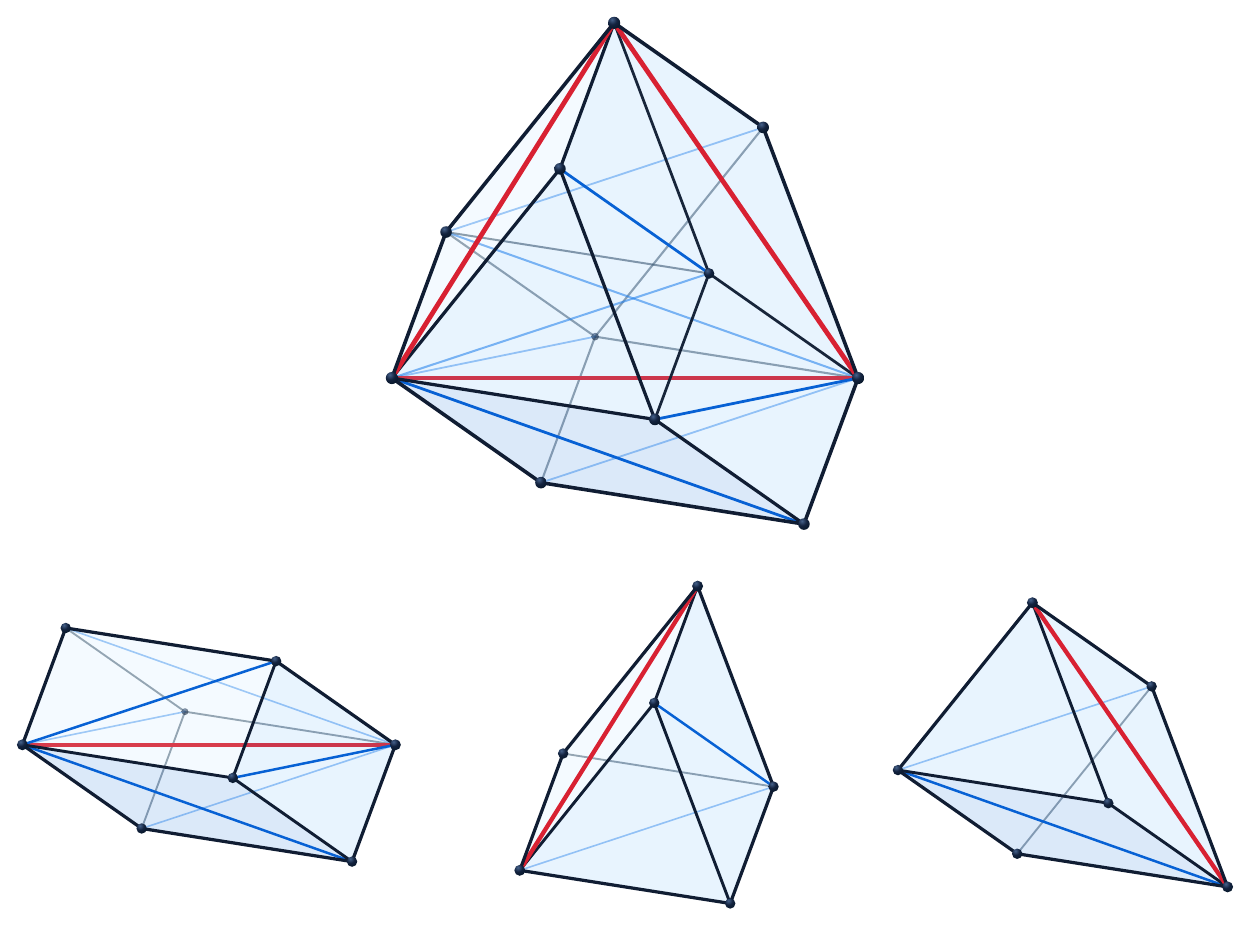}
\setlength{\abovecaptionskip}{8pt}
\caption{The $T_-$ of Proposition~\ref{prop:minimal} for $w_1<w_2<w_3<w_4$.}
\label{fig:minimal-triangulation}
\end{figure}

\begin{proof}
    We prove the statement for $T_-$. Since $w$ and $-w$ produce the same pulling refinements, there is no loss of generality in assuming $w_2<w_3$.
    
    If $T_-$ is not flag then the unique possible minimal non-face of size at least three is of the form
    \[
    v_1=(a,1,2), \ 
    v_2=(2,3,2), \ \text{ and } 
    v_3=(b,3,3),
    \]
    with $a,b \in\{1,4\}$, since these are the only triplets of vertices using each one of the three negative edges in the bipartite graph of $\mathcal{H}$.

    In fact, these three vertices are a minimal non-face if and only if they are comparable in the coordinate-wise order induced by $w$. The assumption $w_2<w_3$ implies that $v_3$ is bigger than both $v_1$ and $v_2$. Also, $v_1>v_2$ is impossible since that would give the contradiction $w_3<w_1<w_3$ in the second coordinate. Hence, we conclude that $v_1<v_2<v_3$, which is equivalent to $w_1<w_3$ and $w_a<w_2<w_b$. Hence, $a\ne b$ and $w_2$ is indeed neither the minimum nor the maximum of $\{w_a,w_b,w_2\}$ while $w_3$ is the maximum of $\{w_1,w_2,w_3\}$.
    
    Conversely, let $\{a,b\}=\{1,4\}$ with $w_a=\min\{w_1,w_4\}$ and $w_b=\max\{w_1,w_4\}$. The conditions on $w_2$ and $w_3$ are then equivalent to
    \[
    w_a < w_2 < w_b,
    \quad
    w_1<w_3.
    \]
    Assuming this, the same three vertices above are a minimal non-face in $T_-$.
\end{proof}
\FloatBarrier

The conditions in each part of Proposition~\ref{prop:minimal} 
are met by six permutations of $\{w_1,w_2,w_3,w_4\}$. The ones making $T_-$ non-flag are
\[
\begin{array}{@{}l@{\qquad}l@{\qquad}l@{}}
    w_1 < w_2 < w_3 < w_4, & w_1 < w_2 < w_4 < w_3, & w_4 < w_2 < w_1 < w_3, \\[2pt]
    w_4 < w_3 < w_2 < w_1, & w_3 < w_4 < w_2 < w_1, & w_3 < w_1 < w_2 < w_4.
\end{array}
\]
Since the conditions in the two parts exclude one another, in this example every $w$ makes one of $T_-$ and $T_+$ flag. However, adding one edge to the example prevents this:

\begin{example}

    \label{exm:common-w}
    Consider the hypergraphic polytope
\[
P_{\mathcal{H}} = \Delta_{A_1} + \Delta_{A_2} + \Delta_{A_3} \subseteq \mathbb{R}^5, 
\quad
A_1=\{1,2,4\}, \ A_2=\{1,3\}, \ A_3=\{5,2,3\}.
\]
This is the same as Example~\ref{exm:minimal} except for the new edge $(5,A_3)$. Since this edge lies in no cycle, $P_{\mathcal{H}}$ still has two fine mixed subdivisions $\mathcal{S}_-$ and $\mathcal{S}_+$, obtained by adding  that edge to each spanning tree in Example~\ref{exm:minimal}.

Consider the vertices
    \[
    v_1=(1,1,5), \ 
    v_2=(2,1,2), \ \text{ and } 
    v_3=(4,3,3).
    \]
Each $v_i$ contains one of the positive edges in the unique cycle of $G_{\mathcal{H}}$. Hence, for any two among them there is a cell  of $\mathcal{S}_+$ containing them, but for the three of them there is none.
As a consequence, any $w$ making these vertices pairwise comparable has $\{v_1,v_2,v_3\}$ as a minimal non-face in the linear pulling refinement of $\mathcal{S}_+$. This happens, for example, with $w_5 < w_1 < w_2 < w_3 < w_4$.

If, instead, we take the vertices 
    \[
    v_1=(1,1,5), \ 
    v_2=(2,3,2), \ \text{ and } 
    v_3=(4,3,3)
    \]
then we get a minimal non-face of size three for the linear pulling refinement of  $\mathcal{S}_-$, with the same ordering.
\end{example}

\FloatBarrier

Our following result implies that Example~\ref{exm:minimal}, with $n=4$ and $m=3$, is smallest possible with respect to both parameters. It is also smallest possible with respect to the number of edges in $G_{\mathcal{H}}$, which is seven, since a connected graph with $n+m \ge 7$ vertices needs at least six edges, but exactly six would imply $G_{\mathcal{H}}$ to be a tree and $P_{\mathcal{H}}$ to be a direct sum of simplices.

\begin{proposition}
\label{prop:nonface-bound}
Let $P_{\mathcal{H}}$ be a hypergraphic polytope of dimension $n-1$ and with $m$ summands, so that $G_\mathcal{H}$ has $n$ and $m$ vertices in its two sides. Let $T$ be  a linear pulling triangulation of some fine mixed subdivision $\mathcal{S}$ of $P_{\mathcal{H}}$. Let $F$ be a minimal non-face of $T$ with $|F|\geq 3$. Then $|F|\le \min \{n-1,m\}$.

\end{proposition}

\begin{proof}
Let $F=\{v_1,\dots,v_t\}$. 
Each $v_i$ corresponds to a subgraph in $G_\mathcal{H}$ such that the union of all of them is not contained in any cell of $\mathcal{S}$. In particular, this union contains a minimal non-face $F'$ of $\mathcal{S}$ (where $\mathcal{S}$ is regarded now as a triangulation of $Q_\mathcal{H}$). 
By Lemma~\ref{coro:finespanningtree}, $F'$ equals one side of a cycle in $G_{\mathcal{H}}$. Since such cycles alternate between the set $[n]$ of coordinates and the set $\mathcal{H}$ of summands, we have $|F'|\le \min\{n,m\}$. On the other hand, since each vertex in $F$ meets $F'$ but no proper subset of $F$ covers $F'$, we have $|F|\le |F'|$.

It remains to rule out the possibility that $|F|=n$.  Assume for contradiction that $|F|=n$.  The $F'$ from the previous paragraph must have $|F'|=n$ as well, and each edge of $F'$ must be shared with one and only one of the $v_i$ in $F$; otherwise a proper subset of $F$ would cover $F'$. (In this sentence and in what follows we regard the $v_i$ in $F$ as edge-subsets of $G_{\mathcal{H}}$).
Hence, without loss of generality we can relabel the $v_i$'s and $A_j$'s so that the common edge $v_i\cap F'$ is $(i,A_{i})$, for $i=1,\dots,n$.
Denote $v_i=(v_i^{(1)},\dots, v_i^{(m)})$ the labeling of $v_i$, so that 
\[
v_i=\{(v_i^{(j)},A_j): j \in [m]\}.
\]

We make several claims about the values $v_i^{(j)}$ for $i,j\in [n]$:

\begin{enumerate}
    \item[(i)] $v_i^{(i)}=i$ for all $i$, since $(i,A_i)$ is an edge in $v_i$.
    \item[(ii)] $v_i^{(j)} \ne j$ for $j\ne i$, since otherwise $F\setminus \{v_j\}$ would already cover $F'$, contradicting minimality of $F$ as a non-face.
    \item[(iii)] $v_i^{(j)} = v_k^{(j)}$, for every $k\ne j \ne i$.
    To see this assume without loss of generality that $i=1$ and $k=2$, and consider the vertices $v_1,\dots,v_{n-1}$. The union of their corresponding subgraphs (for the entries with $j\in [n]$, that is, restricted to the sets $A_1,\dots,A_n$) is a forest with $2n$ vertices, so it has at most $2n-1$ edges. Among these we have: the $n-1$ edges of the form $(l, A_l)$, ($l\in [n-1]$); the $n-1$ edges of the form $(v_1^{(j)}, A_j)$  ($j\in [n]\setminus \{1\}$); the edge $(v_2^{(1)}, A_1)$. 

The previous two properties imply these $2n-1$ edges to be distinct, so the union of $v_1,\dots,v_{n-1}$ cannot contain any other edge. In particular, every edge $(v_2^{(j)}, A_j)$ for $j\in [n]\setminus\{1,2\}$ must coincide with the edge $(v_1^{(j)}, A_j)$, as claimed.
\end{enumerate}
This last property implies that $v_i^{(j)}$ is independent of $i$ when $j\ne i$. Call it $\alpha_j$.

Since $T$ is a linear pulling, the vector $w$  induces a total ordering on $F$. If we look at the relative order induced on three vertices, say $v_i < v_j < v_k$, in the coordinate $j$ we get $\alpha_j \le j \le \alpha_j$. But $j = \alpha_j$ contradicts the second property above.
\end{proof}

\section*{Acknowledgements}

This work was initiated during the MSRI Semester on Geometric and Topological Combinatorics in 2017 and continued during the program Combinatorial Geometries and Geometric Combinatorics at the Centre de Recerca Matem{\`a}tica in 2025.

Work of S. Backman was supported by a Zuckerman STEM Postdoctoral Scholarship, DFG--Collaborative Research Center, TRR 109 ``Discretization in Geometry and Dynamics'', a Simons Collaboration Gift \# 854037, and NSF Grant (DMS-2246967), and acknowledges support from  OpenAI for the ChatGPT for Academic Researchers program. Work of F. Santos is supported by grant  PID2022-137283NB-C21  of MCIN/AEI/10.13039/501100011033.
\section*{AI Disclosure}
All mathematics and writing in this article were produced by the authors.  The first author used GPT 6.3 Astra for literature search, generating the bibliography, fixing typos, correcting minor mathematical errors, and producing figures using Python and TikZ.

\renewcommand{\bibliofont}{\linespread{0.94}\footnotesize}
\bibliographystyle{amsplain}
\bibliography{references}

\medskip
\begingroup
\footnotesize
\setlength{\parindent}{0pt}
Department of Mathematics and Statistics, University of Vermont, Burlington, VT 05405, USA

Email address: \url{spencer.backman@uvm.edu}

\smallskip
Departamento de Matemáticas, Estadística y Computación, Universidad de Cantabria, Spain

Email address: \url{francisco.santos@unican.es}\par
\endgroup

\end{document}